\documentclass[11pt]{amsart}
\usepackage[T1]{fontenc}
\usepackage{lmodern}
\usepackage{amsmath,amssymb,amsthm,mathtools,mathrsfs}
\usepackage{enumitem}
\usepackage{microtype}
\usepackage{xcolor}
\definecolor{mcfeditcolor}{RGB}{23,72,133}
\newif\ifmarkmcfrevisions
\markmcfrevisionstrue 
\newcommand{\mcfedit}[1]{{\ifmarkmcfrevisions\color{mcfeditcolor}\fi#1}}

\usepackage{graphicx,float,needspace}
\usepackage[colorlinks=true,linkcolor=blue,citecolor=red,urlcolor=blue]{hyperref}
\hypersetup{pdftitle={Multiplicity one at the first singular time via Gaussian harmonic extensions}}

\numberwithin{equation}{section}
\newtheorem{theorem}{Theorem}[section]
\newtheorem{proposition}[theorem]{Proposition}
\newtheorem{lemma}[theorem]{Lemma}

\theoremstyle{definition}

\newtheorem{remark}[theorem]{Remark}

\newcommand{\cA}{\mathcal{A}}

\newcommand{\cC}{\mathcal{C}}
\newcommand{\cE}{\mathcal{E}}
\newcommand{\cF}{\mathcal{F}}

\newcommand{\cH}{\mathcal{H}}

\newcommand{\cL}{\mathcal{L}}
\newcommand{\cM}{\mathcal{M}}

\newcommand{\cQ}{\mathcal{Q}}

\newcommand{\cS}{\mathcal{S}}

\newcommand{\scV}{\mathscr{V}}

\newcommand{\mbfF}{\mathbf{F}}

\newcommand{\bn}{\mathbf{n}}

\newcommand{\R}{\mathbb R}
\newcommand{\Sph}{\mathbb S}
\newcommand{\eps}{\varepsilon}
\newcommand{\loc}{\mathrm{loc}}

\DeclareMathOperator{\genus}{genus}
\DeclareMathOperator{\Div}{div}

\DeclareMathOperator{\sgn}{sgn}

\DeclareMathOperator{\spt}{spt}

\DeclareMathOperator{\dist}{dist}

\DeclareMathOperator{\Ric}{Ric}

\DeclareMathOperator{\tr}{tr}

\DeclareMathOperator{\Lip}{Lip}

\DeclareMathOperator{\arctanh}{tanh^{-1}}

\newcommand{\one}{\mathbf 1}

\title[MCF Multiplicity 1]{Multiplicity one for mean curvature flow of surfaces at the first singular time}
\date{}

\author{Ao Sun}
\address{Lehigh University, Department of Mathematics, Chandler-Ullmann Hall, Bethlehem, PA 18015}
\email{aos223@lehigh.edu}

\author{Zhihan Wang}
\address{Cornell University, Department of Mathematics, 310 Malott Hall, Ithaca, NY 14853}
\email{zw782@cornell.edu}

\author{Jinxin Xue}
\address{New Cornerstone Science Laboratory, Department of Mathematics, Rm A115, Tsinghua University, Haidian District, Beijing, 100084}
\email{jxue@tsinghua.edu.cn}

\begin{document}
	\begin{abstract}
		We present an alternative proof for multiplicity one of tangent flows at the first singular time of a smooth mean curvature flow of closed embedded surfaces in $\R^3$. The proof is based on a new monotonicity formula.
	\end{abstract}
	\maketitle
	\tableofcontents
	
	\section{Introduction}\label{sec:introduction}

	Let $(M_t)_{0\leq t<T}$ be a smooth mean curvature flow of closed embedded surfaces in $\R^3$, $(x_0,T)$ be a singular point at the first singular time. Ilmanen \cite{Ilmanen95_Sing2D} proved that the time $-1$ slice of every tangent flow at $(x_0, T)$ is a smooth embedded self-shrinker $S$ with integer multiplicity $m\geq 1$; he conjectured that $m=1$ in general, known as the \emph{multiplicity-one conjecture} for mean curvature flow.
	Note that when $m=1$, Brakke--White regularity \cite{Brakke78, White05_MCFReg} upgrades weak convergence along the given blow-up sequence to locally smooth convergence for negative times.
	
	The conjecture was settled by Bamler and Kleiner \cite[Theorem 1.2]{BamlerKleiner23_Multiplicity1}, where they introduced the notion of \emph{almost regular flows} and also handled the singularities of later time slices; there are also a number of earlier partial results concerning the conjecture, among which we mention the work of White on mean-convex flows \cite{White03}, the work of Haozhao Li and Bing Wang on MCFs with a type-I bound on mean curvature \cite{LiWang19_extensionMCF}, and the work of the first named author on generic MCFs \cite{sun-generic-multi-1}.

	In this paper, we give an alternative proof of the first-singular-time case \cite[Conjecture 0.4]{ColdingMinicozzi12_generic} of the multiplicity $1$ conjecture. 
	The main theorem states as follows.

	\begin{theorem}\label{thm:main}
		Every tangent flow at the singular point $(x_0,T)$ of the smooth mean curvature flow $(M_t)_{0\leq t<T}$ in $\R^3$ from a closed embedded surface $M_0$ has multiplicity one.
	\end{theorem}
	
	In contrast to Bamler and Kleiner's method, which relies on delicate analysis of the scales of the graphical sheets and the distance between them, this proof aligns with Huisken's proof of multiplicity one for curve-shortening flow \cite{Huisken98_CSF} and Andrews' proof of multiplicity one in the mean-convex case \cite{Andrews12_Noncollapsing}: finding a monotone quantity along the flow, and this quantity rules out higher multiplicity convergence; see the prompt we input into the AI as the starting point of this paper in the AI Declaration section.

	\subsection{Sketch of the proof}\label{subsec:strategy}
	In the following, we consider the rescaled flow 
	\begin{align}\label{eq:intro-rescaling}
		\cM_\tau := e^{\tau/2}(M_{T-e^{-\tau}} - x_0) \,.
	\end{align}
	Ilmanen's compactness argument \cite{Ilmanen95_Sing2D} shows that all subsequential varifold limits as $\tau\to +\infty$ are smooth self-shrinkers in $\R^3$ with the same integer multiplicity $m\geq 1$ (see Lemma \ref{lem:common-multiplicity}). These shrinkers belong to the family $\cS_{\leq\Lambda}$ of nonempty smooth, complete, properly embedded self-shrinkers with genus and entropy $\leq \Lambda$, a fixed constant determined by the initial surface (see Section \ref{subsec:rescaled-conventions}). 
	To illustrate the idea here, we assume for simplicity that the varifold $|\cM_\tau|$ converges to $m|S|$ for a single $S\in\cS_{\leq\Lambda}$ as $\tau\to +\infty$ (the general case is carefully treated later in the paper).
	We assign a unit normal field $\nu_S$ along $S$, and extend it smoothly to a vector field $N_S$ to $\R^3$ with $|N_S|\leq 1$. 
	
	Suppose now that $m\geq 2$. We shall draw a contradiction by combining the following:
	\begin{enumerate}[label={\normalfont(\roman*)},leftmargin=*]
		\item\label{Item_Intro_Ext-energy-mono} (\textit{Extension energy monotonicity})
		For Lipschitz $v:\cM_\tau\to\R$, define its \emph{extension energy} as:
		\begin{align}\label{eq:intro-extension}
			\cE_\tau(v) := \inf_{\substack{U\in H^1(\R^3, d\mu^3)\\ U|_{\cM_\tau}=v}}
			\int_{\R^3}|\nabla U|^2 \ d\mu^3, \qquad \text{ where }\ d\mu^n:=(4\pi)^{-n/2} e^{-|x|^2/4}d\cH^n \,.
		\end{align}
		Here $\cH^n$ is the $n$-dimensional Hausdorff measure, and $d\mu:=d\mu^2$ on surfaces. 
		We prove in Proposition \ref{prop:extension-decay} that if $f_\tau$ solves $\partial_\tau f_\tau=\cL_{\cM_\tau} f_\tau:= (\Delta_{\cM_\tau}-\frac{x}{2}\cdot \nabla_{\cM_\tau})f_\tau$ on $\cM_\tau$, then 
		\begin{align}\label{eq:intro-decay}
			\frac{d}{d\tau}\cE_\tau(f_\tau) = -\frac12\cE_\tau(f_\tau)
			- \int_{\R^3\setminus\cM_\tau}|\nabla^2U_\tau|^2\,d\mu^3.
		\end{align}
		where $U_\tau\in H^1(\R^3, d\mu^3)$ is the minimizing extension of $f_\tau$ that realizes $\cE_\tau(f_\tau)$.
		In particular, the extension energy decreases exponentially under the heat evolution. 
		\item\label{Item_Intro_label-high-ext-energy} (\textit{Alternating functions have high extension energy}) 
		Let $\Omega_\tau$ be open domains in $\R^3$ bounded by $\cM_\tau$ that varies continuously in $\tau$, and let $\nu_\tau$ be the outward unit normal field of $\cM_\tau$. 
		Heuristically, when $\cM_\tau$ is close to $S$, over a large region in $S$, $\cM_\tau$ can be viewed as $m$ sheets of graphs with $\langle N_S, \nu_\tau \rangle$ alternating signs between adjacent sheets (such functions are called \emph{alternating functions} in this manuscript). Hence as $|\cM_\tau|$ approaches $m|S|$, the extension energy of an alternating function should diverge as $m\geq 2$. 
		
		A more precise statement, which will be used in the proof, quantifies the \emph{alternating function} we really use: Fix $K>1$ and an increasing smooth odd function $\psi: \R\to [-1, 1]$ such that $\psi|_{[1,+\infty)}=1$, define \[
		F_K(z) := \psi(K^{-1}\arctanh z), \qquad g_\tau:= F_K(\langle N_S, \nu_\tau \rangle) \in C^\infty(\cM_\tau) \,. 
		\] 
		(Note that $F_K(\pm 1)=\pm 1$ and $F_K\to 0$ on each compact subset of $(-1, 1)$ as $K\to +\infty$.) 
		Then we prove in Proposition \ref{prop:cost-diverges} that for every $\eps\in (0, 1/2)$, as $\tau\to +\infty$ we have, \[
		\cC_{\eps}(\tau) := \inf\{\cE_{\tau}(v): v\in \Lip(\cM_\tau),\, |v|\leq 1,\, \|v-g_\tau\|_{L^2_{\mu}}\leq \eps\} \to +\infty \,.
		\]
		Here $L^2_\mu$ denotes the Gaussian-$L^2$ norm on $\cM_\tau$. 
		Its proof is a direct compactness argument. 
		\item\label{Item_Intro_eps-nbhd-preserve} (\textit{$\eps$-neighborhood of alternating functions is almost preserved under heat evolution})
		To apply the first two ingredients, we may hope that the alternating functions $g_\tau$ almost satisfy a heat evolution along $\cM_\tau$. This is unfortunately not true. Instead, we show in Section \ref{sec:restoration} that for every $0<\eps\ll 1$ there exist $K_\eps\gg 1$ (used to define $g_\tau$) and $L_\eps\gg 10$, such that if $a\gg_{\eps, \cM} 1$, then for every $v_\tau$ solving $(\partial_\tau - \cL_{\cM_\tau})v_\tau = 0$ over $\tau\in [a, a+2L_\eps]$ such that $|v_a|\leq 1$, $\|v_a-g_a\|_{L^2_\mu}\leq \eps$, there holds, \[
		|v_\tau|\leq 1, \ \ \forall\, \tau\in [a, a+2L_\eps]\,; \qquad  \inf_{\tau\in [a+L_\eps, a+2L_\eps]} \|\Phi\circ v_\tau - g_\tau\|_{L^2_\mu} < \eps \,.
		\]  
		Here $\Phi(z):= \sgn(z)\min\{2|z|, 1\}$ pushes $\{|z|\geq 1/2\}$ to $\pm 1$, so that by pre-composing $\Phi$, $v_\tau$ could be $\eps$-close to the alternating function $g_\tau$ as stated above.
	\end{enumerate}
	We can now finish the contradiction argument. Fix $\eps\in (0, 1/2)$ such that \ref{Item_Intro_eps-nbhd-preserve} holds. $\forall\, a\gg_{\eps, \cM} 1$, take $v_a\in C^\infty(\cM_a)$ such that \[
	|v_a|\leq 1, \qquad \|v_a-g_a\|_{L^2_\mu}\leq \eps, \qquad \cE_a(v_a) \leq \cC_\eps(a) + 1 \,.
	\] 
	
	Let $v_\tau$ be its heat evolution over $\tau\in [a, a+2L_\eps]$. Then \ref{Item_Intro_eps-nbhd-preserve} gives $a'\in [a+L_\eps, a+2L_\eps]$ such that \[
	|v_{a'}|\leq 1\,; \qquad  \|\Phi\circ v_{a'} - g_{a'}\|_{L^2_\mu} < \eps
	\]
	Hence by \ref{Item_Intro_Ext-energy-mono} and definition of $\cC_\eps(\tau)$, since $\Lip \Phi\leq 2$, we have \[
	\cC_{\eps}(a') \leq \cE_{a'}(\Phi\circ v_{a'}) \leq (\Lip\Phi)^2\cdot \cE_{a'}(v_{a'}) \leq 4e^{-L_\eps/2}\cE_{a}(v_a) \leq \frac12 (\cC_\eps(a) + 1) \,.
	\]
	Inductively, this produces $0\leq a_1<a_2<\dots \nearrow +\infty$ such that for every $q\geq 1$, \[
	\cC_\eps(a_{q+1})\leq \frac12 (\cC_\eps(a_q) + 1) \,,
	\]
	which forces $\limsup_{q\to +\infty} \cC_\eps(a_q)<+\infty$, contradicting \ref{Item_Intro_label-high-ext-energy}.
	\medskip 
	
	Finally, we briefly remark on how to deal with the general case when the limit shrinker is not unique. The shrinker compactness results recalled in Section \ref{subsec:rescaled-conventions} imply that $\cS_{\leq\Lambda}$ is compact in the $C^\infty_{\loc}$ topology, and the extension of the unit normal $N_S$ can be chosen to depend continuously on $S\in \cS_{\leq\Lambda}$, up to a sign. Then for each $\tau\gg 1$, we choose $S_\tau\in \cS_{\leq\Lambda}$ such that the varifold distance between $|\cM_\tau|$ and $m|S_\tau|$ tends to $0$ ($S_\tau$ don't need to vary continuously in $\tau$, but for $\tau\gg 1$ with uniformly bounded $|\tau-\tau'|$, $S_\tau$ is close to $S_{\tau'}$), and use them to define the alternating function $g_\tau:= F_K(\langle N_{S_\tau}, \nu_\tau \rangle)$. A slight adjustment of the above argument still holds under this setup.

	\medskip 
	
	The ingredients \ref{Item_Intro_Ext-energy-mono} and \ref{Item_Intro_label-high-ext-energy} discussed above have natural generalization to higher dimensional cases. However, the smoothness of the support of the limiting shrinkers and the proof of \ref{Item_Intro_eps-nbhd-preserve} essentially use the Gauss-Bonnet formula and do not have direct generalizations.

	\subsection{Organization}
	We recall basic facts in mean curvature flow in Section \ref{sec:preliminaries}. Then we prove the monotonicity \eqref{eq:intro-decay} of the extension energy $\cE_\tau$ in Section \ref{sec:extensions}. Section \ref{sec:labels} is devoted to the study of alternating functions $g_\tau$ and their behavior under weak convergence. Based on this, we prove in Section \ref{sec:restoration} that the $\eps$-neighborhood of $g_\tau$ is almost preserved under heat evolution along mean curvature flow. The proof of Theorem \ref{thm:main} is assembled in Section \ref{sec:iteration}.

	\subsection*{Acknowledgment}
	A.S. is supported by the Simons Travel Support for Mathematicians. J. X. is supported by the National Natural Science Foundation of China (Grant No. 12271285, 11790273), and by the New Cornerstone Investigator program and Xiaomi Foundation. Moreover, J. X. is a member of IAS supported by the Shiing-Shen Chern Member Fund this semester.

	\subsection*{AI disclosure statement}
	The main argument in this paper arose from extensive interactions with GPT-6 Astra. The authors started with prompting ``It is known that Colding-Minicozzi entropy is monotone decreasing along the mean curvature flow. Find other quantities that are monotone along a mean curvature flow of closed surfaces in $\R^3$.'' After several rounds of chats, the LLM suggested Proposition \ref{prop:extension-decay} and \cite{MaDu10}, and pointed out that it carries the information of multi-sheets. This led to this project.
	The authors then independently reorganized the exposition for the result.

	\section{Preliminaries}\label{sec:preliminaries}
	Throughout this paper, we shall use the letter $C$ to denote a constant that is allowed to vary from line to line (or even within the same line); we shall stress the functional dependence of any such constant on geometric quantities by including them in brackets, writing things like $C=C(\eps)$.
	
	To save notation, we also write $A\sim_{a, b, \dots} A'$ (resp. $A\lesssim_{a, b, \dots} A'$, $A\gtrsim_{a, b, \dots} A'$) if for some constant $C(a, b, \dots)>1$, \[
	C(a, b, \dots)^{-1}A'\leq A\leq C(a, b, \dots)A'\,; \quad (\,\text{resp. }  A\leq C(a, b, \dots) A'; \ \ A\geq C(a, b, \dots)^{-1}A'. \,)
	\] 
	And the notation $A\gg_{a,b,\dots} A'$ (resp. $A\ll_{a,b,\dots} A'$) stands for $A\geq C(a,b,\dots) A'$ (resp. $A\leq C(a,b,\dots)^{-1} A'$) for some sufficiently large constant $C>1$ depending on $a, b, \dots$.  
	
	\subsection{Basic geometric set-up}
	Throughout the paper, we use $\nabla$ for covariant differentiation, with an ambient or surface subscript when the distinction is needed. For tangent fields $X,Y$ on a surface, define the second fundamental form, the mean curvature vector and the normal projection of position vector by
	\begin{align*}
		A(X,Y) :=(\nabla_XY)^\perp, & & 
		H :=\tr A,  & &
		x^\perp := \langle x,\nu\rangle\nu \,.
	\end{align*}
	Both $A$ and $H$ are independent of the choice of unit normal $\nu$; $H$ points inward on a round sphere.
	
	Let $\cH^n$ denote $n$-dimensional Hausdorff measure and 
	\begin{align*}
		d\mu^n:= (4\pi)^{-n/2}e^{-|x|^2/4}\,d\cH^n,\qquad 
		d\mu:=d\mu^2.
	\end{align*}
	be Gaussian measures. For a measurable subset $\Omega$ of a $2$-dimensional surface $\Sigma\subset \R^3$, denote its \emph{Gaussian area} by $\cF[\Omega]:=\int_\Omega d\mu$ as the usual convention. Also, following Colding-Minicozzi \cite{ColdingMinicozzi12_generic}, the \emph{entropy} of $\Sigma$ is
	\begin{align*}
		\lambda[\Sigma]:=\sup_{x\in\R^3,\ s>0}\cF[s^{-1}(\Sigma - x)]  \,.
	\end{align*}
	Note that by considering a regular point $x\in \Sigma$ and sending $s\searrow 0$, we always have $\lambda[\Sigma]\geq 1$; and an upper bound on $\lambda[\Sigma]$ is equivalent to a uniform upper bound on the area ratio $r^{-2}\cH^2(\Sigma\cap B_r(p))$ for all $r>0$ and $p\in \R^3$. Thus, if $\lambda[\Sigma]\leq \Lambda<+\infty$, then we have
	\begin{align}\label{eq:tail-control}
		\cF[\Sigma\setminus B_R] \lesssim \Lambda e^{-R^2/8} \,. 
	\end{align}
	
	For scalar or vector fields on $\Sigma$, we work with their weighted $L^2$ norm,
	\begin{align*}
		\|v\|_{L^2_\mu(\Sigma)}^2:=\int_\Sigma|v|^2\,d\mu.
	\end{align*}
	We omit the surface from the subscript when there's no confusion. 
	The ambient Ornstein--Uhlenbeck operator and its intrinsic counterpart are
	\begin{align*}
		\cL U := \Delta U-\frac12\langle x,\nabla U\rangle, & &
		\cL_\Sigma v := \Delta_\Sigma v-\frac12\langle x^T,\nabla v\rangle.
	\end{align*}
	Here $x^T$ is the tangential projection of the position vector $x$. The drift divergence of a vector field $X$ on $\Sigma$ is
	\begin{align*}
		\Div_\mu X := \Div_\Sigma X-\frac12\langle x^T,X\rangle
	\end{align*}
	It is the adjoint of $-\nabla_\Sigma$ in $L^2_\mu(\Sigma)$, and $\cL_\Sigma = \Div_\mu\nabla$.
	For ambient fields we use the same notation $\Div_\mu X:=\Div_{\R^3}X-\frac12\langle x,X\rangle$, and $\cL=\Div_\mu\nabla$.
	
	We use $g(\Sigma)$ to denote the genus of a surface $\Sigma\subset \R^3$. A particularly useful fact about $2$-dimensional surfaces is Ilmanen's local Gauss-Bonnet estimate \cite[Theorem 3]{Ilmanen95_Sing2D} (with outer radius twice the inner radius):
	\begin{align*}
		\int_{\Sigma\cap B_R} |A|^2\ d\cH^2 \lesssim \int_{\Sigma\cap B_{2R}} |H|^2\ d\cH^2
		+ \lambda[\Sigma] + g(\Sigma) \,.
	\end{align*}
	We shall use the adjusted version later: By $|H|^2\leq2|H+x^\perp/2|^2+|x|^2/2$, we have
	\begin{align}\label{eq:local-curvature}
		\int_{\Sigma\cap B_R}(1+|x|^2+|A|^2)\ d\mu \lesssim_R \int_{\Sigma\cap B_{2R}} |H+x^\perp/2|^2\ d\mu + \lambda[\Sigma] + g(\Sigma) \,.
	\end{align}

	\subsection{Rescaled mean curvature flow}\label{subsec:rescaled-conventions}
	In this paper, a \emph{mean curvature flow} is a smooth time parametrized family of embedded closed surfaces $t\mapsto M_t$ in $\R^3$ over $[0, T)$ solving \[
	(\partial_t x)^\perp = H 
	\]
	under any parametrization. See \cite{Mantegazza2011} for a detailed introduction.
	Suppose $T>0$ is the first singular time, and $(x_0, T)$ is a fixed singular point throughout the paper.
	We consider its rescaled flow \[
	\cM_\tau := e^{\tau/2} (M_{T-e^{-\tau}} - x_0 )
	\]
	which admits a normal parametrization solving the \emph{rescaled mean curvature flow} (RMCF) equation 
	\begin{align}\label{eq:RMCF-equ}
		\partial_\tau x = H + \frac12 x^\perp \,. 
	\end{align}
	In the following, all time derivatives for functions along the surfaces $\cM_\tau$ are derivatives in this normal parametrization. We fix $\Lambda>1$ throughout the paper such that 
	\begin{align}
		\sup_\tau\lambda[\cM_\tau] \leq \Lambda\,, \qquad g(M_0) \leq \Lambda \,.
		\label{Equ_Prelim_Entropy-genus-bd}
	\end{align}
	The following discussion on Huisken's monotonicity suggests that the first inequality only depends on the initial data, which guarantees the existence of such $\Lambda<+\infty$.
	
	For each $\tau$, let $\Omega_\tau \subset \R^3\setminus \cM_\tau$ be the precompact region bounded by $\cM_\tau$, and let $\nu_\tau$ be the outward unit normal field of $\Omega_\tau$.
	The evolution of Gaussian area $d\mu|_{\cM_\tau}$ and normal field $\nu_\tau$ are
	\begin{align}\label{eq:weighted-area-evolution}
		\partial_\tau(d\mu|_{\cM_\tau}) = -\left|H+\frac12x^\perp\right|^2\ d\mu\,, \qquad
		\partial_\tau\nu_\tau = -\nabla_{\cM_\tau}\left\langle H+\frac12x^\perp, \nu_\tau \right\rangle \,.
	\end{align}
	Integrating this along $\cM_\tau$ and in time gives the Huisken's monotonicity formula \cite{Huisken90_Mono}, \[
	\frac{d}{d\tau} \cF[\cM_\tau] = -\int_{\cM_\tau} \left|H+\frac12x^\perp\right|^2\ d\mu \,.
	\]
	Hence the entropy $\tau\mapsto \lambda[\cM_\tau]$ is non-increasing along the RMCF. We record the following consequence of it for later use.
	\begin{lemma} \label{lem:slow-variation} 
		For every fixed $d>0$ and $\Psi\in C^\infty_c(\R^3\times\R^3)$, as $a\nearrow +\infty$ there holds
		\begin{align}\label{eq:slow-variation}
			\int_a^{\infty} \|H+x^\perp/2\|_{L^2_\mu(\cM_\tau)}^2\ d\tau +
			\sup_{a\leq \tau\leq a+d} \left| \int_{\cM_\tau}\Psi(x, \nu_\tau)\ d\mu - \int_{\cM_a}\Psi(x,\nu_a)\ d\mu \right| \to 0 \,.
		\end{align}
	\end{lemma}
	\begin{proof}
		Integrating Huisken's monotonicity formula in time yields 
		\begin{align}\label{eq:integral-Huisken-mono}
			\int_{a}^{\infty}\|H+x^\perp/2\|_{L^2_\mu(\cM_\tau)}^2\ d\tau = \cF[\cM_{a}] - \lim_{\tau\to +\infty} \cF[\cM_\tau]< +\infty.
		\end{align}
		Hence the first term of \eqref{eq:slow-variation} tends to $0$.
		Also, differentiate using \eqref{eq:RMCF-equ} and \eqref{eq:weighted-area-evolution} gives,
		\begin{align*}
			\frac{d}{d\tau}\int_{\cM_\tau}\Psi(x,\nu_\tau)\ d\mu 
			& = \int_{\cM_\tau} \nabla_x\Psi\cdot \big( H+\frac{x^\perp}2\big)
			- \nabla_\nu\Psi\cdot \nabla\langle H + \frac{x^\perp}2,\nu_\tau\rangle
			- \big|H+\frac{x^\perp}2\big|^2\Psi \ d\mu  \\
			& = \int_{\cM_\tau} \nabla_x\Psi\cdot \big( H+\frac{x^\perp}2\big)
			+ \Div_\mu(\nabla_\nu\Psi)^T\cdot \langle H + \frac{x^\perp}2,\nu_\tau\rangle
			- \big|H+\frac{x^\perp}2\big|^2\Psi \ d\mu
		\end{align*}
		Note that $|\Div_\mu (\nabla_\nu\Psi)^T| \lesssim_\Psi |A|+|x|+1$, hence by \eqref{eq:local-curvature} and upper bound on entropy and genus,
		\begin{align*}
			\left|\frac{d}{d\tau}\int_{\cM_\tau}\Psi(x,\nu_\tau)\ d\mu\right| 
			\lesssim_{\Psi, \Lambda} \|H+x^\perp/2\|_{L^2_\mu(\cM_\tau)} + \|H+x^\perp/2\|_{L^2_\mu(\cM_\tau)}^2 \,.
		\end{align*}
		
		Integrating this over $[a, a+d]$ and using the Cauchy-Schwarz inequality, we bound the second term in \eqref{eq:slow-variation} by a constant multiple of the first term and its square root, thus it also tends to zero.
	\end{proof}
	
	Using Huisken's monotonicity formula and the local Gauss-Bonnet formula, Ilmanen \cite[Theorem 2 and Section 4]{Ilmanen95_Sing2D} proved that every subsequential long-time weak limit of $\cM_\tau$ (known as a \emph{tangent flow} at $(x_0,T)$) is a smooth, complete, properly embedded surface in $\R^3$ with integer multiplicity and genus $\leq \Lambda$, solving the elliptic equation $H+x^\perp/2=0$ (any such surface is called a \emph{self-shrinker}). 
	
	Let $\cS_{\leq\Lambda}$ denote the family of nonempty smooth, complete, properly embedded, oriented, self-shrinkers in $\R^3$ with genus and entropy at most $\Lambda$. 
	The smooth compactness theorem \cite[Theorem 0.2]{ColdingMinicozzi12_compactness}, together with the finite-topology formulation in \cite[Theorem 1.1 and Lemma A.2]{SunWang2020compactness}, gives compactness of $\cS_{\leq\Lambda}$ in $C^\infty_{\loc}$ topology, with multiplicity-one convergence of the shrinkers themselves.
	Also by \cite{ColdingMinicozzi12_generic}, $\cF[S]=\lambda[S]\geq 1$ for every $S\in \cS_\Lambda$; 
	and by \cite[Corollary 0.3]{CM25_Frankel}, every element in $\cS_{\leq\Lambda}$ is connected. 
	The following Lemma guarantees that the multiplicity of tangent flows is a single integer.
	\begin{lemma}\label{lem:common-multiplicity}
		Under the set-up above, there is an integer $1\leq m\leq \Lambda$ such that for every $\tau_j\to\infty$, up to a subsequence $|\cM_{\tau_j}|\to m|S|$ as varifolds for some $S\in\cS_{\leq\Lambda}$.
		
		In particular, we can choose $S_\tau\in\cS_{\leq\Lambda}$ for every $\tau\geq -\ln T$ (not necessarily continuous in $\tau$) such that $S_\tau=S_{\lfloor\tau\rfloor}$ and
		\begin{align}\label{eq:reference-choice}
			\lim_{\tau \to +\infty} \dist_{\mbfF}(|\cM_\tau|, m|S_\tau|)  = 0,
		\end{align}
		where $\dist_{\mbfF}$ is the varifold distance on compact subsets of $\R^3$. 
	\end{lemma}
	
	\begin{proof}
		The varifold convergence follows by the standard Brakke compactness theorem \cite{Brakke78}. To see that the multiplicity doesn't change among different limit, note that in the local varifold topology, the orbit $\{\cM_\tau:\tau\geq a\}$ is precompact and connected for every $a\geq -\ln T$. Thus its subsequential limit set
		\begin{align*}
			\mathscr V:= \bigcap_{a\geq -\ln T} \overline{\{\cM_\tau:\tau\geq a\}}.
		\end{align*}
		is also compact and connected. By Ilmanen \cite[Theorem 2 and Section 4]{Ilmanen95_Sing2D} as discussed above, $\scV$ lies in the finite union of the compact sets
		\begin{align*}
			\mathscr V_k:=\{kS:S\in\cS_{\leq\Lambda}\},\qquad k\in\mathbb N,\quad 1\leq k\leq \Lambda \,.
		\end{align*}
		But $\scV_k$ are clearly pairwise disjoint, hence forces $\scV$ to lie in a single $\mathscr V_m$. This proves the consistence of multiplicity. 
		Then $S_\tau=S_{\lfloor\tau\rfloor}\in \cS_{\leq \Lambda}$ can be chosen such that $\dist_\mbfF(|\cM_{\lfloor\tau\rfloor}|, m|S_{\lfloor\tau\rfloor}|)\leq 2\dist_\mbfF(|\cM_{\lfloor\tau\rfloor}|, \scV_m)$.
	\end{proof}

	We conclude this section with the following extension Lemma of unit normal fields for self-shrinkers in $\cS_{\leq \Lambda}$.
	\begin{lemma}[Normal extensions and consistent signs]\label{Lem_Pre_Ref-normal}
		For every $S\in\cS_{\leq\Lambda}$ oriented by a unit normal field $\nu_S$, we can choose a smooth vector field $N_S = N_{S, \nu_S}$ on $\R^3$ such that
		\begin{align}\label{eq:normal-field-properties}
			|N_S|\leq 1, \qquad   N_S|_S=\nu_S , \qquad   N_{S,-\nu_S} = -N_{S,\nu_S} \,;
		\end{align}
		and that
		\begin{enumerate} [label={\normalfont(\roman*)},leftmargin=*]
			\item for every $R>0$ and integer $k\geq 0$, $\sup_{S\in \cS_{\leq \Lambda}}\|N_S\|_{C^k(B_R)}<+\infty$;
			\item if $S_j\to S$ locally smoothly as unoriented surfaces, then there are signs $\sigma_j\in\{-1,1\}$ such that
			\begin{align}\label{eq:normal-field-convergence}
				\sigma_j N_{S_j}\to N_S\quad\text{in }C^\infty_{\loc}(\R^3).
			\end{align}
			\item The orientation of the references shrinkers in \eqref{eq:reference-choice} can be chosen so that, for every fixed $0<d, R<\infty$ and $k\geq 0$,
			\begin{align}\label{eq:oriented-reference-consistency}
				\lim_{a\to +\infty} \sup_{a\leq\tau\leq a+d} \|N_{S_\tau}-N_{S_a}\|_{C^k(B_R)} = 0
			\end{align}
		\end{enumerate}
	\end{lemma}
	
	\begin{proof}
		By the $C^\infty_{\loc}$-compactness of $\cS_{\leq \Lambda}$, there exists a smooth function $\mathfrak r: [0, +\infty)\to (0, +\infty)$, constant near $0$ and such that for every $S\in \cS_{\leq \Lambda}$, the closest point projection map $\pi_S$ to $S$ is a well-defined smooth map on the tubular neighborhood $B_{4\mathfrak r}(S):= \bigcup_{x\in S} B_{4\mathfrak r(|x|)}(x)$, with  \[
		\|\pi_S\|_{C^k(B_{\mathfrak r}(S)\cap B_R)} \leq C(k, R, \cS_{\leq \Lambda}) \,.
		\] 
		Fix $\eta\in C^\infty_c([0,1), [0,1])$ such that $\eta=1$ near $0$, we define
		\begin{align*}
			N_S(x):= \eta\left(\mathfrak r(|x|)^{-2}\dist(x, S)^2\right) \cdot\nu_S(\pi_S(x)) 
		\end{align*}
		which is smooth in $B_{2\mathfrak r}(S)$ and vanishes near its boundary, hence extends by $0$ to $\R^3$ as a smooth global vector field.
		The construction gives \eqref{eq:normal-field-properties}, the uniform local derivative bounds, and continuous dependence on the oriented surfaces \eqref{eq:normal-field-convergence}.
		
		To prove \eqref{eq:oriented-reference-consistency}, first note that reversing the orientation on any $S_\tau$ doesn't change \eqref{eq:reference-choice}. We now specify the orientations on $S_\tau$ as follows. By Lemma \ref{lem:slow-variation} and \eqref{eq:reference-choice}, whenever $a_j\to +\infty$ such that $|\cM_{a_j}|\to m|S|$ for $S\in \cS_{\leq \Lambda}$, for every sequence $\tau_j\in [a_j, a_j+1]$ we have $S_{\tau_j}\to S$ in $C^\infty_\loc$ as unoriented surfaces. Therefore, since shrinkers in $\cS_{\leq \Lambda}$ are connected and has nonempty intersection with $B_4$, there exist some $c>0$ and $\tau_0\gg 1$ and every $a\geq \tau_0$, a chosen orientation on $S_a$ uniquely determines an orientation on $S_\tau$ for every $\tau\in [a, a+1]$ such that \[
		\|N_{S_\tau, \nu_{S_\tau}} - N_{S_a, \nu_{S_a}}\|_{C^1(B_{10})} < c < \|N_{S_\tau, -\nu_{S_\tau}} - N_{S_a, \nu_{S_a}}\|_{C^1(B_{10})} \,.
		\] 
		Inductively, this specifies the orientation on $S_\tau$ for every $\tau\geq \tau_0$, and  \eqref{eq:oriented-reference-consistency} follows from \eqref{eq:normal-field-convergence}.
	\end{proof}

	\section{Gaussian harmonic extensions}\label{sec:extensions}
	
	For every closed embedded surface $\Sigma\subset \R^{3}$ and Lipschitz function $v: \Sigma\to \R$, we define its extension energy as 
	\begin{align}\label{eq:extension-energy-R^(3)}
		\cE_{\Sigma}(v) := \inf\left\{ 
		\int_{\R^{3}}|\nabla U|^2 \ d\mu^{3}: 
		U\in H^1(\R^{3}, d\mu^{3}),\ U|_\Sigma=v \right\}\,.
	\end{align} 
	
	\begin{lemma}\label{lem:extension-existence}
		For every Lipschitz $v:\Sigma\to \R$ with $\cE_\Sigma(v)<+\infty$, the minimum $\cE_\Sigma(v)$ is attained by a unique $U\in H^1(\R^{3},d\mu^{3})$ with $U|_\Sigma=v$.
		Moreover, 
		\begin{enumerate}[label={\normalfont(\roman*)},leftmargin=*]
			\item $U$ is continuous on $\R^{3}$, $C^\infty$ in $\R^{3}\setminus \Sigma$, has $\sup_{\R^{3}} |U|\leq \sup_\Sigma |v|$, and solves 
			\begin{align}\label{eq:ambient-harmonic}
				\cL U=\Delta U-\frac12\langle x,\nabla U\rangle=0 \,.
			\end{align}
			\item for every Lipschitz $\Phi:\R\to\R$,
			\begin{align}\label{eq:lipschitz-extension}
				\cE_\Sigma(\Phi\circ v)\leq\Lip(\Phi)^2\cE_\Sigma(v),
			\end{align}
		\end{enumerate}
	\end{lemma}
	\begin{proof}
		To prove the existence, take a minimizing sequence $U_j\in H^1(\R^3, d\mu^3)$ for $\cE_\Sigma$. Since truncating $U_j$ in $[-\|v\|_{L^\infty}, \|v\|_{L^\infty}]$ doesn't change its trace on $\Sigma$ and doesn't increase the Dirichlet energy, we may assume $|U_j|\leq \|v\|_{L^\infty}$. Then by the fast decay of the Gaussian weight and Rellich compactness theorem, up to a subsequence, $U_j$ converges to some $U$ weakly in $H^1$ and strongly in $L^2$, which attains the minimum $\cE_\Sigma$, and hence solves the equation \eqref{eq:ambient-harmonic} by taking variations supported away from $\Sigma$.
		$\sup_\Sigma|U|\leq \sup_\Sigma|v|$ follows just from the construction.
		The continuity/smoothness of $U$ follows from classical elliptic theory. 
		
		The uniqueness of the minimizing extension $U$ follows from strict convexity of the Dirichlet energy.

		Finally, \eqref{eq:lipschitz-extension} follows simply by definition of $\cE_\Sigma$ since for every extension $U$ of $v$, $\Phi\circ U$ is an extension of $\Phi\circ v$ with $|\nabla(\Phi\circ U)|\leq \Lip(\Phi)|\nabla U|$ a.e. on $\R^{3}$.  
		
	\end{proof}
	
	Now we can state the main result of this section: For a RMCF $\tau\mapsto \cM_\tau$ in $\R^{3}$ and a bounded $C^1$ function $v$ along it, we denote for simplicity $\cE_\tau(v):= \cE_{\cM_\tau}(v(\cdot, \tau))$. This coincides with the notation in \eqref{eq:intro-extension}.
	\begin{proposition}[Extension-energy monotonicity]\label{prop:extension-decay}
		Let $f$ be a bounded smooth solution of $\partial_\tau f=\cL_{\cM_\tau} f$ along a RMCF $\tau\mapsto \cM_\tau$ of closed embedded surfaces in $\R^{3}$ for $\tau\in[a,b]$. Then
		\begin{align}\label{eq:extension-decay}
			\frac{d}{d\tau}\cE_\tau(f_\tau) = -\frac12\cE_\tau(f_\tau) -\int_{\R^{3}\setminus\cM_\tau}|\nabla^2U_\tau|^2\ d\mu^{3} \,;
		\end{align}
		where $U_\tau$ is the unique minimizing extension of $f_\tau$ from Lemma \ref{lem:extension-existence}. In particular, 
		\begin{align}\label{eq:extension-integrated}
			\cE_b(f_b)\leq e^{-(b-a)/2}\cE_a(f_a) \,.
		\end{align}
	\end{proposition}
	\begin{proof} 
		Let $O_\tau$ be a component of $\R^3\setminus \cM_\tau$, with the unit outward normal field $n_\tau$ on the boundary. 
		Then along $\partial O_\tau$, \[
		\partial_\tau f_\tau = \partial_\tau U_\tau + \langle H+x^\perp/2, \nabla U_\tau \rangle \,,
		\]
		Hence by $\cL U_\tau=0$, integration by parts yields,
		\begin{align}
			\begin{split}
				\sqrt{4\pi}\cdot \frac{d}{d\tau} \int_{O_\tau}|\nabla U_\tau|^2\ d\mu^3
				& = \int_{O_\tau}2\sqrt{4\pi}\,\langle \nabla U_\tau, \nabla\partial_\tau U_\tau \rangle\ d\mu^3 
				+ \int_{\partial O_\tau}
				\langle H+x^\perp/2, n_\tau\rangle|\nabla U|^2 \ d\mu \\
				& = \int_{\partial O_\tau} 2\partial_{n_\tau}U_\tau\cdot \partial_\tau f_\tau + \langle H+x^\perp/2, n_\tau\rangle \bigl(|\nabla U_\tau|^2 - 2(\partial_{n_\tau} U_\tau)^2 \bigr)  \ d\mu \,.
			\end{split} \label{eq:hadamard}
		\end{align}
		While by the evolution equation, 
		\begin{align}
			\partial_\tau f_\tau 
			= \cL_{\cM_\tau} f_\tau = \cL U_\tau - \nabla^2U_\tau(n_\tau, n_\tau) + \langle H+x^\perp/2, n_\tau\rangle \cdot \partial_{n_\tau} U_\tau \,, \label{Equ_Lf_tau=nabla^2U+HD_nU}
		\end{align}
		hence by $\cL U_\tau=0$ on $O_\tau$ we have
		\begin{align}
			\sqrt{4\pi}\cdot \frac{d}{d\tau} \int_{O_\tau}|\nabla U_\tau|^2\ d\mu^3 
			= \int_{\partial O_\tau} -2\partial_{n_\tau}U_\tau\cdot  \nabla^2 U_\tau(n_\tau, n_\tau) + \langle H+x^\perp/2, n_\tau\rangle |\nabla U_\tau|^2  \ d\mu \,.  \label{Equ_d_tau cE(tau)}
		\end{align}
		
		On the other hand, we derive a weighted Reilly identity from the Bochner formula to handle the first term on the right hand side: since $\cL U_\tau = 0$ on $O_\tau$, we have
		\begin{align*}
			\frac12 \cL|\nabla U_\tau|^2 = |\nabla^2 U_\tau|^2 + \frac12|\nabla U_\tau|^2 \,.
		\end{align*}
		Since for every vector field $X$ tangent to $\partial O_\tau$, $\langle\nabla(\partial_{n_\tau} U_\tau), X\rangle = \nabla^2 U_\tau(X, n_\tau) - \langle A(\nabla f_\tau, X), n_\tau\rangle$.
		Integrating the identity above over $O_\tau$ and using \eqref{Equ_Lf_tau=nabla^2U+HD_nU} give,
		\begin{align*}
				& \sqrt{4\pi}\cdot\int_{O_\tau} |\nabla^2 U_\tau|^2+\frac12|\nabla U_\tau|^2\ d\mu^3 
				\ = \int_{\partial O_\tau} \nabla^2 U_\tau(\nabla U_\tau, n_\tau)\ d\mu \\
				& \qquad = \int_{\partial O_\tau} \partial_{n_\tau}U_\tau\cdot \nabla^2 U_\tau(n_\tau, n_\tau) 
				+ \langle \nabla_{\cM_\tau} (\partial_{n_\tau}U_\tau), \nabla f_\tau \rangle + \langle A(\nabla f_\tau, \nabla f_\tau), n_\tau \rangle \ d\mu \\
				& \qquad = \int_{\partial O_\tau} 2\partial_{n_\tau}U_\tau\cdot \nabla^2 U_\tau(n_\tau, n_\tau) 
				- \langle H + x^\perp/2, n_\tau \rangle |\partial_{n_\tau}U_\tau|^2 + \langle A(\nabla f_\tau, \nabla f_\tau), n_\tau \rangle \ d\mu
			\end{align*}
			Since $|\nabla U_\tau|^2= |\nabla f_\tau|^2+ |\partial_{n_\tau}U_\tau|^2$ on $\partial O_\tau$, plugging this into \eqref{Equ_d_tau cE(tau)} gives,
			\begin{align*}
				& \sqrt{4\pi}\left( \frac{d}{d\tau} \int_{O_\tau}|\nabla U_\tau|^2\ d\mu^3 + \frac12 \int_{O_\tau}|\nabla U_\tau|^2\ d\mu^3 \right)  \\
				& \qquad = -\sqrt{4\pi}\cdot\int_{O_\tau} |\nabla^2 U_\tau|^2\ d\mu^3 +
				\int_{\partial O_\tau} \langle H+x^\perp/2, n_\tau\rangle |\nabla f_\tau|^2 + \langle A(\nabla f_\tau, \nabla f_\tau), n_\tau \rangle  \ d\mu \,. 
			\end{align*}
			
			Now we take sum over all components of $\R^3\setminus \cM_\tau$. Since each point on $\cM_\tau$ belongs to exactly two complementary components with opposite outward normals, the last two terms on the right hand side are canceled under the sum. This proves \eqref{eq:extension-decay}.
			\eqref{eq:extension-integrated} then follows by integrating \eqref{eq:extension-decay}.
		\end{proof}
		
		\begin{remark}[A shrinker eigenvalue bound]\label{rem:eigenvalue}
			If $\Sigma$ is a closed embedded self-shrinker and $\cL_\Sigma f=-\lambda f$ with $\lambda>0$, then $e^{-\lambda\tau}f$ solves the heat equation on the static shrinker. \eqref{eq:extension-decay} becomes 
			\begin{align*}
				\left(2\lambda-\frac12\right)\cE_\Sigma(f) = \int_{\R^3\setminus\Sigma} |\nabla^2U|^2\,d\mu^3\geq0.
			\end{align*}
			Since a nonconstant trace has positive extension energy, $\lambda\geq1/4$. This recovers the Gaussian counterpart of the Reilly-formula argument of Choi-Wang \cite{ChoiWang83_1steigen}. See also \cite{MaDu10, DingXin13_shrinkerEigenv, BrendleTsiamis24} for similar calculations for shrinkers.
		\end{remark}
		
		We close this section by recording the elementary $L^2$ heat-energy identity: Let $\cM_\tau,\ f_\tau$ be the same as in Proposition \ref{prop:extension-decay},
		If $|f_a|\leq 1$, then the maximum principle gives $|f_\tau|\leq 1$ and \[
		\frac{d}{d\tau}\int_{\cM_\tau}f_\tau^2\ d\mu
		= -2\int_{\cM_\tau}|\nabla f_\tau|^2\ d\mu
		-\int_{\cM_\tau}|H+x^\perp/2|^2f_\tau^2\ d\mu
		\]
		In particular, integrating over $[a, b]$ gives,
		\begin{align}\label{eq:heat-energy}
			\int_a^b\ d\tau \int_{\cM_\tau}|\nabla f_\tau|^2\ d\mu  \leq \frac12\cF[\cM_a] \,.
		\end{align}

		\section{Alternating functions built from the normal}\label{sec:labels}
		
		We construct alternating functions introduced in Section \ref{subsec:strategy}, and discuss basic properties of them in this section. In the following, we fix a smooth odd function $\psi:\R\to[-1,1]$ such that $\psi(s)=1$ for $s\geq 1$. For $K\geq 1$, define $F_K:[-1,1]\to [-1,1]$ by
		\begin{align}\label{eq:profile}
			F_K(z):=\psi\left(K^{-1}\arctanh z\right) \quad (-1<z<1),\qquad 
			F_K(\pm1):= \pm 1 \,.
		\end{align}
		This is smooth, odd, and constant near each endpoint: $F_K(z)=\pm 1$ for $\pm z\geq\tanh K$. Constants in the following will always depend on $\psi$ and won't be specified explicitly.
		
		\subsection{Divergence of the extension energy} \label{sec:expensive}
		
		The following Proposition guarantees that for surfaces $\Sigma_j$ varifold-close to some reference surface of multiplicity $>1$, small perturbations of alternating functions of $\Sigma_j$ will have diverging extension energy $\cE_{\Sigma_j}$.
		
		\begin{proposition} \label{prop:cost-diverges}
			We work under the following setup 
			\begin{itemize} 
				\item Let $S_j\subset\R^{3}$ be nonempty smooth properly embedded oriented surfaces without boundary, $1\leq j\leq \infty$, such that \[
				\sup_{j}\lambda[S_j] < +\infty \,, \qquad 
				S_j \to S_\infty \ \text{ in }C^1_{\loc} \text{ as }j\to \infty \,.
				\]
				Also let $N_j$ be $C^1$-vector fields on $\R^{3}$ $(1\leq j\leq +\infty)$ such that $|N_j|\leq 1$, $N_j|_{S_j}$ is a unit normal field of $S_j$, and that $N_j\to N_\infty$ in $C^1_{\loc}(\R^{3})$ as $j\to \infty$.
				\item Let $\Omega_j\subset\R^{3}$ be bounded open sets with smooth boundaries $\Sigma_j:=\partial\Omega_j$, $1\leq j<+\infty$, and let $\nu_j$ be their outward unit normals. Suppose $m\geq 1$ is an integer and \[
				\sup_{j}\lambda[\Sigma_j] < +\infty \,, \qquad 
				|\Sigma_j| \to m|S_\infty| \ \text{ as varifolds when }j\to \infty \,.
				\] 
				\item Fix $K\geq 1$, and let $g_j:= F_K(\langle N_j, \nu_j\rangle)\in C^1(\Sigma_j)$ be the \emph{$K$-approximate alternating function} on $\Sigma_j$. 
			\end{itemize}
			If $m\geq 2$, then for $\eps\in (0, \cF[S_\infty]^{1/2}/2)$, as $j\to \infty$ there holds
			\begin{align}
				\|1-g_j^2\|_{L^1_\mu(\Sigma_j)} \to 0\,; & \ \ &
				\cC_\eps(j) := \inf\{\cE_{\Sigma_j}(v): v\in \Lip(\Sigma_j),\, |v|\leq 1,\, \|v-g_j\|_{L^2_\mu}\leq \eps \} \to +\infty \,. \label{Equ_Diverg-Ext-energy}
			\end{align}
		\end{proposition}
		
		\begin{proof}
			First note that by varifold convergence $|\Sigma_j|\to m|S_\infty|$, as $j\to \infty$ there holds 
			\begin{align}
				\|1-g_j^2\|_{L^1_\mu(\Sigma_j)} & = \int_{\Sigma_j} 1-F_K^2(\langle N_j, \nu_j\rangle)\ d\mu \to m \int_{S_\infty} 1- F_K^2(\pm\langle N_\infty, N_\infty\rangle)\ d\mu = 0 \,; \label{Equ_|1-g_j^2|-to-0} \\
				\|g_j - N_j\cdot\nu_j\|_{L^2_\mu}^2 & = \int_{\Sigma_j} \big( F_K(\langle N_j, \nu_j\rangle) - \langle N_j, \nu_j\rangle \big)^2 d\mu \to m\int_{S_\infty} \big( F_K(\pm 1) \mp 1 \big)^2 d\mu = 0 \,. \label{Equ_|g_j-<N_j,nu_j>|-to-0} 
			\end{align}
			This proves the first assertion in \eqref{Equ_Diverg-Ext-energy}.
			
			To prove the second assertion, suppose for contradiction that, after passing to a subsequence, $\cC_\eps(j)$ remain bounded. Hence there are $v_j\in \Lip(\Sigma_j)$ with $|v_j|\leq 1$, $\|v_j-g_j\|_{L^2_\mu}\leq \eps$ and uniformly bounded $\cE_{\Sigma_j}(v_j)$, realized by the ambient extensions $U_j\in H^1(\R^{3},d\mu^{3})$ with $|U_j|\leq 1$ by Lemma \ref{lem:extension-existence}.
			The entropy bound on $\Sigma_j$ guarantees that the characteristic functions $\one_{\Omega_j}$ have locally bounded variation.
			Thus up to a further subsequence,
			\begin{align} 
				U_j \rightharpoonup U_\infty\ \text{ in }H^1_{\loc}(\R^{3}), \qquad
				U_j\to U_\infty\ \text{in }L^2_{\loc}(\R^{3}),\qquad 
				\one_{\Omega_j} \to\one_{\Omega_\infty} \ \text{in }L^2_{\loc}(\R^{3}) \,;
				\label{eq:flux-convergences}
			\end{align}
			for some $U_\infty\in H^1(\R^{3}, d\mu^{3})$ with $|U_\infty|\leq 1$ and Caccioppoli set $\Omega_\infty\subset \R^{3}$ with $\spt \partial_*\Omega_\infty \subset S_\infty$, and thus has boundary measure $\cH^2\llcorner \partial_*\Omega_\infty\leq \|S_\infty\|$.
			Hence as $j\to \infty$, for every $\eta\in C^\infty_c(\R^3, [0, 1])$,
			\begin{align*}
				& \langle \eta^2 v_j, \nu_j\cdot N_j \rangle_{L^2_\mu} 
				= \int_{\Omega_j} (4\pi)^{-1}\cdot \Div(e^{-|x|^2/4}U_j N_j\eta^2)\ d\cH^{3} \\
				& \qquad\qquad  \to \int_{\Omega_\infty} (4\pi)^{-1}\cdot\Div(e^{-|x|^2/4}U_\infty N_\infty\eta^2)\ d\cH^{3} 
				= \int_{\partial_*\Omega_\infty} \eta^2U_\infty\cdot \langle\nu_{\Omega_\infty}, N_\infty\rangle\ d\mu \leq \cF[S_\infty] \,.
			\end{align*}
			Here the first equality follows from the divergence Theorem, the convergence follows from \eqref{eq:flux-convergences}.
			On the other hand,
			\begin{align*}
				\langle v_j, \nu_j\cdot N_j \rangle_{L^2_\mu(\Sigma_j)} 
				& = \|g_j\|_{L^2_\mu}^2 - \langle g_j, g_j-N_j\cdot \nu_j\rangle_{L^2_\mu} - \langle g_j-v_j, N_j\cdot \nu_j\rangle_{L^2_\mu} \\
				& \geq \|g_j\|_{L^2_\mu}^2 - \|g_j\|_{L^2_\mu}\cdot \|g_j-N_j\cdot \nu_j\|_{L^2_\mu} - \eps \cF[\Sigma_j]^{1/2} \,. 
			\end{align*}
			Hence by \eqref{Equ_|1-g_j^2|-to-0} and \eqref{Equ_|g_j-<N_j,nu_j>|-to-0}, for every $\eta\in C^\infty_c(\R^3, [0, 1])$, 
			\begin{align*}
				\cF[S_\infty] & \geq \lim_{j\to \infty} \langle v_j, \nu_j\cdot N_j \rangle_{L^2_\mu(\Sigma_j)} 
				- \langle (1-\eta^2) v_j, \nu_j\cdot N_j \rangle_{L^2_\mu(\Sigma_j)} \\ 
				& \geq \liminf_{j\to \infty}  \|g_j\|_{L^2_\mu}^2 - \|g_j\|_{L^2_\mu}\cdot \|g_j-N_j\cdot \nu_j\|_{L^2_\mu} - \eps \cF[\Sigma_j]^{1/2} - \int_{\Sigma_j} 1-\eta^2\ d\mu \\
				& = m\cF[S_\infty] - \eps (m\cF[S_\infty])^{1/2} - \int_{\Sigma_\infty} m(1-\eta^2)\ d\mu
			\end{align*}
			Let $\eta$ approximate constant function $1$, this contradicts $\eps\in (0, \cF[S_\infty]^{1/2}/2)$ and $m\geq 2$.
		\end{proof}

		\subsection{Energy estimate of alternating functions}
		We also record an estimate on the Dirichlet energy of the alternating functions $g_j$, 
		which will be used in Section \ref{sec:restoration}. 
		\begin{lemma}\label{lem:spatial-label}
			Let $S_j, N_j$, $\Sigma_j=\partial \Omega_j, \nu_j, g_j, m$ be the same as in the set up of Proposition \ref{prop:cost-diverges} (we allow $m=1$). 
			Suppose in addition,
			\begin{align*}
				\|H_{\Sigma_j}+x^\perp/2\|_{L^2_\mu}\to 0, \qquad
				\genus(\Sigma_j)\leq \Lambda,\qquad \lambda[\Sigma_j],\ \lambda[S_j]\leq \Lambda \,.
			\end{align*}
			Then for every $R>1$, there holds 
			\begin{align}\label{eq:spatial-label-bound}
				\limsup_{j\to\infty} \int_{\Sigma_j\cap B_R} |\nabla g_j|^2\,d\cH^2
				\leq C\big(\Lambda, R, \sup_j\|N_j\|_{C^1(B_{R+1})}\big)\cdot K^{-1} \,.
			\end{align}
		\end{lemma}
		
		\begin{proof} 
			We first compute of $|\nabla g_j|^2$ (recall that $g_j:=F_K(\langle N_j, \nu_j\rangle)$). Let $z_j:=\langle N_j,\nu_j\rangle$, so that $\{|z_j|\leq\tanh K\}\subset \Sigma_j$ is where $\nu_j$ makes an angle of at least a fixed amount with $\pm N_j$. Let $N_j^T$ be the tangential part of $N_j$ on $\Sigma_j$, and $A_j, H_j, \kappa_j$ be the second fundamental form, the mean curvature and the Gauss curvature of $\Sigma_j$ respectively. 
			Then under an orthonormal frame $\{e_1, e_2\}$ of $\Sigma$,
			\begin{align}
				\begin{split}
					|\nabla g_j|^2 
					& = F_K'(z_j)^2\cdot \sum_{\alpha=1,2} \left( \langle \nabla_\alpha N_j, \nu_j \rangle - \langle A_j(e_\alpha, N_j^T), \nu_j\rangle \right)^2 \\
					& \leq 2 F_K'(z_j)^2\cdot \left( |\nabla N_j|^2 + |\langle A_j(\cdot, N_j^T), \nu_j\rangle|^2 \right) \,. 
				\end{split} \label{Equ_|Dg_j|-est}
			\end{align}
			Since for every $2\times 2$ symmetric matrix $\cA$ there holds $\cA^2 = (\tr \cA) \cA - (\det \cA) I_2$, hence \[
			|\langle A_j(\cdot, N_j^T), \nu_j\rangle|^2 = \langle  H_j, A_j(N_j^T, N_j^T) \rangle - \kappa_j |N_j^T|^2 \leq |H_j||A_j| - \kappa_j(|N_j|^2- z_j^2) \,.
			\]
			And then \eqref{Equ_|Dg_j|-est} yields,
			\begin{align*}
				|\nabla g_j|^2 \leq 2 F_K'(z_j)^2\cdot \left( |\nabla N_j|^2 + |H_j||A_j| - \kappa_j(|N_j|^2-z_j^2) \right) \,.  
			\end{align*}
			We now show that for every $R>1$, let $\zeta\in C^\infty_c(B_{R+1})$ be a cut-off function that $=1$ on $B_R$, then
			\begin{align}
				(\mathrm{I}):=\lim_{j\to \infty} \int_{\Sigma_j} F_K'(z_j)^2\cdot ( |\nabla N_j|^2 + |H_j||A_j|)\cdot \zeta\ d\mu = 0 \,;  \label{Equ_Label-energy_int(|DN_j|^2+|H_j||A_j|)-to-0} 
			\end{align}
			\begin{align}
				(\mathrm{II}):=\limsup_{j\to \infty} \int_{\Sigma_j} -\zeta\cdot F_K'(z_j)^2(|N_j|^2-z_j^2)\cdot \kappa_j \ d\mu 
				\leq C\big(\Lambda, R, \sup_{j}\|N_j\|_{C^1(B_{R+1})} \big)\cdot K^{-1} \,;  \label{Equ_Label-energy_int(kappa_j)-bd} 
			\end{align}
			These together prove \eqref{eq:spatial-label-bound} and the Lemma.
			
			To prove \eqref{Equ_Label-energy_int(|DN_j|^2+|H_j||A_j|)-to-0}, recall that $F_K'(z)=0$ on $\{|z|>\tanh K\}$.
			Hence denote for simplicity $\breve\Sigma_{j, R}:= \Sigma_j\cap B_{R+1}\cap\{|z_j|\leq \tanh K\}\subset \Sigma_j$,  we have
			\begin{align*}
				(\mathrm{I}) \leq \|F_K\|_{C^1}\cdot \left( \limsup_{j\to \infty} \int_{\breve\Sigma_{j,R}} |\nabla N_j|^2\ d\mu + \|H_j\|_{L^2_\mu(\breve\Sigma_{j, R})}\cdot\|A_j\|_{L^2_\mu(\Sigma_j\cap B_{R+1})} \right)
				= 0 \,.
			\end{align*}
			Here the last equality holds since as $j\to \infty$, $\|H_j+x^\perp/2\|_{L^2_\mu(\Sigma_j\cap B_{R+1})}\to 0$ by the assumption, $\cH^2(\breve\Sigma_{j, R}) \to 0$ by the varifold convergence $|\Sigma_j|\to m|S_\infty|$, $|\nabla N_j|^2, |x^\perp|$ are uniformly bounded on $\breve\Sigma_{j, R}$ by the assumption, and \[
			\sup_j\int_{\Sigma_j\cap B_{R+1}} |A_j|^2\ d\cH^2 < \infty
			\]
			by Ilmanen's local Gauss-Bonnet estimate as in \eqref{eq:local-curvature}. This proves the estimate of $(\mathrm{I})$ in \eqref{Equ_Label-energy_int(|DN_j|^2+|H_j||A_j|)-to-0}.
			
			To prove \eqref{Equ_Label-energy_int(kappa_j)-bd}, we reduce the order of the curvature term by using the fact that the Gauss curvature density $\kappa_j\,\omega_{\Sigma_j}$ is the pullback of $\omega_{\Sph^2}$ via the Gauss map $\nu_j: \Sigma_j\to \Sph^2$, where here and below, $\omega_\Sigma$ denotes the area form of a surface $\Sigma$. 
			
			For $\bn\in \R^3$ with $|\bn|\leq 1$ and $p\in \Sph^2$, define \[
			W_K(\bn,p) := F_K'(\langle \bn,p\rangle)^2\cdot (|\bn|^2-\langle \bn,p\rangle^2)\,. 
			\qquad
			c_K(\bn) := \frac1{4\pi}\int_{\Sph^2} W_K(\bn,p)\,\omega_{\Sph^2}(p)\,, 
			\]
			\paragraph{\textbf{Claim.}} We have $|c_K(\bn)|\lesssim K^{-1}$; and there exists $\alpha_K\in \Omega^1(\bar B^3_1(0)\times \Sph^2)$ such that 
			\begin{align}
				(d\,\alpha_K)|_{(\bn,p)} = (d_{\bn}\alpha_K)|_{(\bn,p)} + 
				(W_K(\bn, p) - c_K(\bn))\omega_{\Sph^2|_p} \qquad 
				\label{Equ_Label-energy_D al_K=d_n al_K+else} \\
				\left|\alpha_K|_{(\bn,p)}\right| + \left|d_\bn \alpha_K|_{(\bn, p)} \right| \lesssim K^{-1} + C_K(2-|\bn|^2-\langle\bn, p\rangle^2)^{1/2} \,. 
				\label{Equ_Label-energy_|c_K|,|al_K|,|D al_K|-bd}
			\end{align}
			Here $d_\bn\alpha_K\in \Omega^2(\bar B^3_1(0)\times \Sph^2)$ denotes the exterior differential of $\alpha_K$ in $\bn$-variable.
			\begin{proof}[Proof of the Claim.]  
				
				Note that for each $\bn$, $(W_K(\bn,\cdot)-c_K(\bn))\omega_{\Sph^2}$ has integral zero, and then there is a unique coexact one-form $\alpha_K(\bn,\cdot)\in \Omega^1(\Sph^2)$ satisfying $d\,\alpha_K(\bn,\cdot)=(W_K(\bn,\cdot)-c_K(\bn))\,\omega_{\Sph^2}$, and the uniqueness guarantees its smooth dependence on $\bn$. 
				With this, \eqref{Equ_Label-energy_|c_K|,|al_K|,|D al_K|-bd} is automatic when $\langle \bn, p\rangle^2\leq 1/2$ by taking $C_K\gg 1$. 
				
				We now make $\alpha_K$ explicit and work out the estimate when $\langle \bn, p\rangle^2\geq 1/2$.    
				First note that since $W_K$ is invariant under $SO(3)$-diagonal action, hence $c_K(\bn)$ depends only on $|\bn|$ (so we abuse the notation to simply denote $c_K(|\bn|)$), and by coarea formula, 
				\begin{align}
					c_K(|\bn|) = \frac12 \int_{-1}^1 F_K'(|\bn|z)^2(|\bn|^2 - |\bn|^2z^2)\ dz
					= \frac1{2|\bn|} \int_{-|\bn|}^{|\bn|} F_K'(t)^2(|\bn|^2 - t^2)\ dt \ 
					\lesssim K^{-1} \,.  \label{Equ_Label-energy_Def-c_K}
				\end{align}
				Now, for $\bn=|\bn|\hat\bn\in \bar B^3_1(0)$ and $p\in \Sph^2$, parametrizing $\Sph^2$ by $z:=\langle \hat \bn, p\rangle$ and the longitude $\theta$ about $\hat\bn$, we define \[
				\alpha_K(\bn, p) := -B_{K,|\bn|}(z)\,d\theta
				= -B_{K,|\bn|}(z)\cdot (1-z^2)^{-1}\langle \hat\bn\times p, dp\rangle \,.
				\] 
				which is automatically coexact in $p$; and to make $d\,\alpha_K(\bn, \cdot) = (W_K(\bn,\cdot)-c_K(\bn))\,\omega_{\Sph^2}$, we let
				\begin{align*}
					B_{K,a}(z):=\int_{-1}^z F_K'(as)^2(a^2-a^2s^2)-c_K(a)\ ds\,, \quad a\in [0, 1] \,.
				\end{align*}
				(Here we use the fact that $\omega_{\Sph^2}= -dz\wedge d\theta$). By \eqref{Equ_Label-energy_Def-c_K}, $B_{K,a}(-1)=B_{K,a}(1) = 0$, which ensures that $\alpha_K(\bn, \cdot)$ is smooth at the poles $\pm \hat\bn$, and that $B_{K,a}$ is an odd function in $z$. 
				
				Now, to prove \eqref{Equ_Label-energy_|c_K|,|al_K|,|D al_K|-bd}, by \eqref{Equ_Label-energy_Def-c_K} and smoothness of $\alpha_K$, it suffices to check that when $|\bn|=1$ and $p=\pm \bn$, there holds \[
				\alpha_K(\bn, p) = 0, \qquad |\nabla_\bn \alpha_K(\bn, p)|\lesssim K^{-1} \,.
				\]
				The first follows from the definition. To prove the second inequality,  notice that $F_K$ is constant near $\pm 1$, and hence \[
				\alpha_K(\bn, p) = \begin{cases}
					-c_K(|\bn|)(1+\langle \hat\bn, p\rangle)^{-1}\cdot \langle\hat\bn\times p, dp\rangle \ & \text{ near } \{p=\bn\}\,; \\
					c_K(|\bn|)(1-\langle \hat\bn, p\rangle)^{-1}\cdot \langle\hat\bn\times p, dp\rangle \ & \text{ near } \{p=-\bn\}\,. 
				\end{cases} 
				\]
				The estimate on $|\nabla_\bn \alpha_K(\bn, \pm \bn)|$ then follows from \eqref{Equ_Label-energy_Def-c_K}. This finishes the proof of Claim.
			\end{proof}
			
			With the \textbf{Claim}, and note that on each $\Sigma_j$, the natural map $\varphi_j:=(N_j|_{\Sigma_j}, \nu_j):\Sigma_j\to \bar B^3_1(0)\times \Sph^2$ pulls back $W_K(\bn, p)\,\omega_{\Sph^2}$ to $F'_K(z_j)^2(|N_j|^2-z_j^2)\cdot\kappa_j\, \omega_{\Sigma_j}$, we thus have $\beta_j:= \varphi_j^* \alpha_K \in \Omega^1(\Sigma_j)$ satisfies 
			\begin{align}
				\begin{split}
					& |\beta_j| + \left|d\beta_j - F'_K(z_j)^2(|N_j|^2-z_j^2)\cdot\kappa_j\, \omega_{\Sigma_j} \right| \\ 
					& \qquad \lesssim |\nabla\varphi_j|(1+|\nabla N_j|)\cdot \left( K^{-1}+C_K(2-|N_j|^2-z_j^2)^{1/2} \right) + |\nabla \nu_j|^2\cdot K^{-1} \\
					& \qquad \lesssim (|\nabla N_j| + |A_j|)(1+|\nabla N_j|)\left( K^{-1}+C_K(2-|N_j|^2-z_j^2)^{1/2} \right) + |A_j|^2\cdot K^{-1} \,.
				\end{split} \label{Equ_label-energy_|beta_j|+|dbeta_j|<1/K}
			\end{align}
			Therefore, denote for simplicity $\tilde\zeta:= \zeta\cdot (4\pi)^{-1}e^{-|x|^2/4}$, then
			\begin{align*}
				(\mathrm{II}) & = \limsup_{j\to \infty} \int_{\Sigma_j} \left( -d\beta_j + d\beta_j - F'_K(z_j)^2(|N_j|^2-z_j^2)\cdot\kappa_j\, \omega_{\Sigma_j} \right)\cdot\zeta\cdot (4\pi)^{-1}e^{-|x|^2/4} \\
				& = \limsup_{j\to \infty} \int_{\Sigma_j} -\beta_j\wedge d\tilde\zeta + \left( d\beta_j - F'_K(z_j)^2(|N_j|^2-z_j^2)\cdot\kappa_j\, \omega_{\Sigma_j} \right)\cdot\tilde\zeta \\
				& \lesssim_\Lambda \|\tilde\zeta\|_{C^1}\cdot\limsup_{j\to \infty}\ D_j \cdot \left(K^{-1} + C_K\left\|2-|N_j|^2-z_j^2\right\|^{1/2}_{L^1(\Sigma_j\cap B_{R+1})} \right) \\
				& \leq C\big(\Lambda, R, \sup_{j}\|N_j\|_{C^1(B_{R+1})} \big)\cdot K^{-1} \,.
			\end{align*}
			where the second-to-last inequality follows from Stokes Theorem and \eqref{Equ_label-energy_|beta_j|+|dbeta_j|<1/K}, with \[
			D_j:= \|(|\nabla N_j|+|A_j|)(1+|\nabla N_j|)\|_{L^2(\Sigma_j\cap B_{R+1})}\, + \|A_j\|_{L^2(\Sigma_j\cap B_{R+1})}^2 \leq C(R, \Lambda, \sup_j\|N_j\|_{C^1(B_{R+1})}) \,,
			\]
			by the assumptions and Ilmanen's local Gauss-Bonnet estimate as in \eqref{eq:local-curvature}. And the last inequality follows again from that $\|2-|N_j|^2-z_j^2\|_{L^1(\Sigma_j\cap B_{R+1})}\to 0$ by the varifold convergence $|\Sigma_j|\to m|S_\infty|$ as $j\to \infty$. This proves \eqref{Equ_Label-energy_int(kappa_j)-bd}.
		\end{proof}

		\section{Heat evolution of alternating functions} \label{sec:restoration}
		Throughout this section, we keep the setup as in the beginning of Section \ref{subsec:rescaled-conventions}: Let $\Lambda>1$, $\tau\mapsto \cM_\tau$ be a closed smooth RMCF in $\R^3$ with entropy and genus $\lambda[\cM_\tau],\, g(M_\tau)\leq \Lambda$ for every $\tau$, such that each $\cM_\tau$ bounds a domain $\Omega_\tau$ in $\R^3$ that varies continuously in $\tau$. Let $\nu_\tau$ be the outward normal field of $\Omega_\tau$ along $\cM_\tau$. 
		As in Lemma \ref{lem:common-multiplicity}, for $\tau\gg 1$, we fix a choice of smooth reference shrinker $S_\tau$ and its extended normal field $N_{S_\tau}$ that satisfy Lemma \ref{Lem_Pre_Ref-normal}. 
		For $K\geq 1$ (to be determined), using the profile $F_K$ in \eqref{eq:profile}, we define
		\begin{align}\label{eq:labels}
			g^a_\tau:=F_K(\nu_\tau\cdot N_{S_a}),\quad \forall\, \tau\geq a\,; \qquad  
			g_\tau:= g^\tau_\tau \,.
		\end{align}
		Both take values in $[-1,1]$. $g^a_\tau$ varies smoothly in time, while $g_\tau$ need not vary continuously. The goal of this section is to prove the following. 
			Roughly speaking, the heat flow along $\cM_\tau$ almost preserves the $\eps$-neighborhood of the alternating functions: If a bounded solution starts $\eps$-close to $g_a$, then after some Lipschitz map, it is still $\eps$-close to $g_\tau$ at some time $\tau \in [a+L,a+2L]$. 
		\begin{lemma}\label{Lem_g_tau-nbhd-restored-heat-evol}
			For every $\eps\in (0, 10^{-4}\Lambda^{-1})$, there are $L(\Lambda, \eps),\ K(\Lambda, \eps)> 10$ and $T(\eps,\cM, \Lambda)\gg 1$ with the following property. 
			Define $g_\tau^a$ using the profile parameter $K$ above in \eqref{eq:labels}. If $a\geq T$ and $v_\tau$ solves $(\partial_\tau-\cL_{\cM_\tau})v_\tau=0$ on $\tau\in[a, a+2L]$, with \[
			|v_a|\leq1,\qquad \|v_a-g_a\|_{L^2_\mu}\leq\eps,
			\]
			then $|v_\tau|\leq 1$ throughout that interval and \[
			\inf_{\tau\in[a+L, a+2L]} \|\Phi(v_\tau)-g_\tau\|_{L^2_\mu}<\eps,  \qquad 
			\text{where } \Phi(z):=\sgn(z)\min\{2|z|,1\} \,.
			\]
		\end{lemma}
		
		The starting point is the following consequence of the log-Sobolev inequality.
		\begin{lemma}\label{lem:restore}
			Let $\Sigma\subset \R^3$ be a smooth closed surface, $f,g:\Sigma\to[-1,1]$ are Lipschitz functions with 
			\begin{align}
				\int_\Sigma(1-fg)\ d\mu\leq 10^{-2} \,. \label{Equ_Heat-evol_int(1-fg)-bd}
			\end{align}
			Then
			\begin{align}\label{eq:restoration}
				\|\Phi(f)-g\|_{L^2_\mu(\Sigma)}^2 \leq 100\int_\Sigma |\nabla (f-g)|^2 + |H_\Sigma + x^\perp/2|^2 + (1-|g|)^2\ d\mu \,.
			\end{align}
		\end{lemma}
		\begin{proof}
			First note that for every $s, t\in [-1, 1]$, it's easy to check that 
			\begin{align}
				|\Phi(s) - t| \leq 2(|s-t|-1/4)_+ + (1-|t|) \,. \label{eq:clipping-pointwise}
			\end{align}
			Hence it suffices to bound $L^2$ of $u:=(|f-g|-1/4)_+$. By Brendle's log-Sobolev inequality \cite{Brendle22_logSob}, \[
			\int_\Sigma u^2 \log\left( \frac{u^2}{\|u\|^2_{L^2_\mu(\Sigma)}}\right)\ d\mu \leq \int_\Sigma 4|\nabla u|^2 + |H_\Sigma + x^\perp/2|^2u^2\ d\mu \,.
			\] 
			While by Jensen's inequality, \[
			\mathrm{LHS} \geq \int_\Sigma u^2 \log\left( \frac{1}{\cF[\{u>0\}]}\right)\ d\mu \,.
			\]
			And since on $\{u>0\}$ there holds $1/16\leq |f-g|^2\leq 2(1-fg)$, which implies \[
			\cF[\{u>0\}] \leq 32 \int_\Sigma (1-fg)\ d\mu < e^{-1} \,.
			\]
			And hence \[
			\|u\|_{L^2_\mu}^2 \leq \int_\Sigma 4|\nabla u|^2 + |H_\Sigma + x^\perp/2|^2 u^2\ d\mu
			\]
			Combined with \eqref{eq:clipping-pointwise}, this proves the Lemma.
		\end{proof}
		
		With this Lemma, and noting that the bound on terms of the RHS of \eqref{eq:restoration} has been derived in \eqref{eq:heat-energy}, Lemma \ref{lem:spatial-label} and Proposition \ref{prop:cost-diverges}.  
		To prove Lemma \ref{Lem_g_tau-nbhd-restored-heat-evol}, it remains to prove smallness of $\int_{\cM_\tau} 1-v_\tau g_\tau\ d\mu$, which involves bounding the time derivative of $g^a_\tau$, as carried out in Section \ref{subsec_correl-moving-label}.

		\subsection{Evolution of $g^a_\tau$} \label{subsec_correl-moving-label}
		\begin{proposition}\label{prop:label-interval}
			Fix $R, K\geq 1$, $d>0$. Let $\chi_R\in C^\infty_c(B_{R+1}, [0, 1])$ be a cut-off function with $\chi_R=1$ on $B_R$ and $|\nabla\chi_R|\leq 2$; let $\tilde g^a_\tau:= \chi_R\, g^a_\tau$. 
			Then,
			\begin{align}\label{eq:interval-label-saturation}
				\limsup_{a\to\infty}\sup_{\tau\in[a,a+d]} \int_{\cM_\tau}\bigl(1-(\tilde g^a_\tau)^2\bigr) + |\tilde g^a_\tau - \tilde g_\tau|^2\ d\mu  \lesssim_\Lambda e^{-R^2/8} \,.
			\end{align}
			\begin{align}\label{eq:interval-label-energy}
				\limsup_{a\to\infty} \int_a^{a+d} \|\nabla \tilde g^a_\tau\|_{L^2_\mu(\cM_\tau)}^2\ d\tau
				\lesssim_{\Lambda} d\left( C(R, \{N_S\}_{S\in \cS}) K^{-1} +  e^{-R^2/8} \right) \,.
			\end{align}
			
			And there are a smooth tangent field $Y_R$ and a scalar $Z_R$ on $\cM_\tau$ such that
			\begin{align}\label{eq:label-time-decomposition}
				\partial_\tau (\tilde g^a_\tau) = \Div_\mu Y_R + Z_R, \qquad 
				\lim_{a\to +\infty}\int_a^{a+d} \,d\tau\int_{\cM_\tau} |Y_R|^2+|Z_R|\ d\mu = 0.
			\end{align}
		\end{proposition}
		\begin{proof}
			To prove \eqref{eq:interval-label-saturation}, recall that by Lemmas \ref{Lem_Pre_Ref-normal}, for every $a_j\to +\infty$, after passing to a subsequence, there exists a shrinker $S\in \cS_{\leq \Lambda}$ and $m>1$ such that for every $\tau_j\in [a_j, a_j+d]$, we have convergences as $j\to \infty$:  
			\begin{align}
				|\cM_{\tau_j}| \to m|S| \text{ as varifolds}, \qquad
				S_{\tau_j} \to S \text{ in }C^\infty_\loc, \qquad 
				\min_{\sigma\in \{\pm 1\}} \|N_{S_\tau} - \sigma N_S\|_{C^1(B_{R+1})} \to 0 \,.
				\label{Equ_heat-evol_M_j,S_j,N_j-converg}
			\end{align}
			Therefore \eqref{eq:interval-label-saturation} follows by Proposition \ref{prop:cost-diverges} \eqref{Equ_Diverg-Ext-energy} and integrating the following over $d\mu$: \[
			|\tilde g^a_\tau - \tilde g_\tau| \leq \|F_K\|_{C^1}\|N_{S_a} - N_{S_\tau}\|_{C^0(B_{R+1})} = o(1) \,.
			\]
			
			To prove \eqref{eq:interval-label-energy}, we shall apply Lemma \ref{lem:spatial-label}.
			Recall that by \eqref{eq:slow-variation}, $\cQ_a:=\int_{a}^{a+d} \|H+x^\perp/2\|_{L^2_\mu(\cM_\tau)}^2\ d\tau \to 0$ as $a\to +\infty$, thus as $a\to +\infty$, \[
			E_a := \{\tau\in [a, a+d]: \|H+x^\perp/2\|_{L^2_\mu(\cM_\tau)}^2 \leq \cQ_a^{1/2}\} \ \ \text{ has }\ \cH^1([a,a+d]\!\setminus\! E_a) \leq \cQ_a^{1/2} \to 0 \,.
			\]
			Thus for $a_j\to +\infty$ as above and $\tau_j\in E_{a_j}$, we have \eqref{Equ_heat-evol_M_j,S_j,N_j-converg} and \[
			\|H+x^\perp/2\|_{L^2_\mu(\cM_{\tau_j})}\to 0, \qquad
			\genus(\cM_{\tau_j})\leq \Lambda, \qquad  \lambda[\cM_{\tau_j}],\ \lambda[S_{\tau_j}]\leq \Lambda \,.
			\] 
			Hence Lemma \ref{lem:spatial-label} applies to $\Sigma_j:=\cM_{\tau_j}$ and yields 
			\begin{align*}
				& \limsup_{j\to \infty} \int_{E_{a_j}} \|\nabla \tilde g^{a_j}_{\tau}\|_{L^2_\mu(\cM_\tau)}^2\ d\tau \\ 
				& \qquad \leq \limsup_{j\to \infty} \int_{E_{a_j}} 
				2\|\nabla( g^{a_j}_{\tau})\|_{L^2_\mu(\cM_\tau\cap B_{R+1})}^2
				+ 2\|\nabla \chi_R\|_{C^0}^2\cdot \mu(\cM_{\tau}\setminus B_R)\ d\tau \\
				& \qquad \lesssim_{\Lambda} d\cdot \left( C(R, \{N_S\}_{S\in \cS}) K^{-1} +  e^{-R^2/8} \right)  \,.
			\end{align*}
			While for $\tau\in [a, a+d]\setminus E_a$, \eqref{Equ_|Dg_j|-est} and \eqref{eq:local-curvature} give the rough estimate
			\begin{align*} 
				\|\nabla \tilde g^a_\tau \|_{L^2_\mu(\cM_\tau)}^2
				\lesssim_{K, R, \{N_S\}_{S\in \cS}} \, 1+\|H+x^\perp/2\|_{L^2_\mu(\cM_\tau)}^2  \,.
			\end{align*}
			Since $\cQ_{a_j}\to 0$, these together prove \eqref{eq:interval-label-energy}.
			
			We finally prove \eqref{eq:label-time-decomposition}. First, for a fixed $a$,
			\eqref{eq:weighted-area-evolution} gives (set $z:= \langle N_{S_a}, \nu_\tau\rangle$)
			\begin{align*}
				\partial_\tau g^a_\tau = F_K'(z)\cdot \Big( \left\langle H+x^\perp/2, \nu_\tau\right \rangle\cdot \langle \nabla_{\nu_\tau}N_{S_a},\nu_\tau\rangle 
				- \left\langle N_{S_a}^T,\, \nabla \langle H+x^\perp/2,\nu_\tau\rangle \right\rangle  \Big) \,.
			\end{align*}
			Hence, define the tangent field and scalar by
			\begin{align*}
				Y & :=-F_K'(z)\langle H+x^\perp/2, \nu_\tau \rangle\cdot N_{S_a}^T \,, \\
				Z & :=\langle H+x^\perp/2, \nu_\tau \rangle \cdot \Div_\mu\big(F_K'(z)N_{S_a}^T \big) + F_K'(z)\langle H+x^\perp/2,\nu_\tau\rangle \langle \nabla_{\nu_\tau}N_{S_a}, \nu_\tau\rangle \,; \\
				Y_R & := \chi_R\cdot Y\,, \qquad \quad Z_R:= \chi_R\cdot Z + \langle \nabla \chi_R, \, g^a_\tau\cdot (H+x^\perp/2) - Y \rangle \,.
			\end{align*}
			We have $\Div_\mu Y_R + Z_R = \partial_\tau (\chi_R\cdot g^a_\tau)$, and \eqref{eq:label-time-decomposition} follows from \eqref{eq:local-curvature}, \eqref{eq:slow-variation} and the estimates below: 
			\begin{align*}
				|Y_R|^2 \lesssim_K |H+x^\perp/2|^2\cdot \one_{B_{R+1}}, \qquad
				|Z_R| \lesssim_{K, R, \{N_S\}_{S\in \cS}}\, |H+x^\perp/2|(1+|A|)\cdot \one_{B_{R+1}} \,.
			\end{align*}
		\end{proof}

		\subsection{Proof of Lemma \ref{Lem_g_tau-nbhd-restored-heat-evol}.} \label{subsec_Pf_g_tau-nbhd-restored}
		We shall apply Lemma \ref{lem:restore} for $f:=v_\tau$ and $g=\tilde g^a_\tau:=\chi_R\, g^a_\tau$, where $R\gg 1$ to be determined later, so we first verify the assumption \eqref{Equ_Heat-evol_int(1-fg)-bd}. Let $Y_R, Z_R$ be determined as in Proposition \ref{prop:label-interval}. Since  
		\begin{align*}
			\frac{d}{d\tau} \left(\int_{\cM_\tau} 1 - \tilde g^a_\tau v_\tau\ d\mu \right) 
			& = \int_{\cM_\tau} - \tilde g^a_\tau\,\cL_{\cM_\tau} v_\tau - v_\tau\, (\Div_\mu Y_R + Z_R) - (1- \tilde g^a_\tau v_\tau)|H+x^\perp/2|^2\ d\mu \\
			& \leq \int_{\cM_\tau} |\nabla v_\tau|(|\nabla \tilde g^a_\tau| + |Y_R|) + |Z_R| \ d\mu 
		\end{align*}
		Thus $\forall\, L>1$ fixed and $\tau\in [a, a+2L]$, integrating the inequality over $[a, a+\tau]$ yields, as $a\to +\infty$, 
		\begin{align*}
			\int_{\cM_\tau} 1 - \tilde g^a_\tau v_\tau\ d\mu 
			& \leq \int_{\cM_a} 1 - \tilde g^a_a v_a\ d\mu \ + \int_a^{a+2L} d\tau \int_{\cM_\tau} |Z_R|\ d\mu \\
			& \ + \left(\int_a^{a+2L} d\tau \int_{\cM_\tau} 2|\nabla v_\tau|^2\ d\mu \right)^{1/2} \cdot
			\left( \int_a^{a+2L} d\tau \int_{\cM_\tau}  |\nabla \tilde g^a_\tau|^2 + |Y_R|^2\ d\mu \right)^{1/2} \\
			& \leq \int_{\cM_\tau} (\tilde g^a_a)^2 - \tilde g^a_a v_a\ d\mu 
			+ C(\Lambda) L^{1/2}\cdot \left( C(R, \{N_S\}_{S\in \cS})K^{-1}+e^{-R^2/8} \right)^{1/2} + o(1) \,.
		\end{align*}
		Here the last inequality follows from \eqref{eq:heat-energy} and Proposition \ref{prop:label-interval}. Since $\|v_a-g_a\|_{L^2_\mu}\leq \eps \leq 10^{-4}\Lambda^{-1}$ by our assumption, choosing $R\geq R_1(\Lambda, L)\gg 1$, we can make $C(\Lambda)L^{1/2}e^{-R^2/16}\leq 10^{-3}$, and
		\begin{align*}
			\int_{\cM_a} (\tilde g^a_a)^2 - \tilde g^a_a v_a\ d\mu \leq \int_{\cM_a} |v_a - \tilde g_a| d\mu \leq \Lambda^{1/2} \|v_a - g_a\|_{L^2_\mu} + C'(\Lambda)e^{-R^2/16} \leq 10^{-3} \,.
		\end{align*}
		Then choosing $K\geq K_1(\Lambda, L, R)\gg 1$ and $T_1(\cM, \lambda, L)\gg 1$ guarantee that \[
		\sup_{\tau\in [a, a+2L]} \int_{\cM_\tau} 1 - \tilde g^a_\tau v_\tau\ d\mu \leq 10^{-2}, \qquad \forall\, a\geq T_1 \,.
		\]
		
		Thus we apply Lemma \ref{lem:restore} to $\Sigma:=\cM_\tau$, $f:=v_\tau$ and $g=\tilde  g^a_\tau$ to conclude that for $a\to +\infty$ and $\tau \in [a, a+2L]$, 
		\begin{align*}
			\|\Phi(v_\tau) - g_\tau\|_{L^2_\mu(\cM_\tau)}^2  
			& \leq 2\|\Phi(v_\tau) - \tilde g^a_\tau\|_{L^2_\mu(\cM_\tau)}^2 + 
			2\|\tilde g^a_\tau - g_\tau\|_{L^2_\mu(\cM_\tau)}^2 \\
			& \leq 200\int_{\cM_\tau} |\nabla (v_\tau -\tilde g^a_\tau)|^2 + |H+x^\perp/2|^2 \ d\mu + C(\Lambda)e^{-R^2/8} + o(1) \,.
		\end{align*}
		Integrating over $[a+L, a+2L]$, \eqref{eq:heat-energy}, \eqref{eq:interval-label-energy} and \eqref{eq:slow-variation} imply that as $a\to +\infty$,
		\begin{align*}
			L\cdot \inf_{\tau\in [a+L, a+2L]} \|\Phi(v_\tau) - g_\tau\|_{L^2_\mu(\cM_\tau)}^2 
			& \leq \int_{a+L}^{a+2L} \|\Phi(v_\tau) - g_\tau\|_{L^2_\mu(\cM_\tau)}^2\ d\tau \\
			& \leq 200 \Lambda + C(\Lambda)L\left( C(R, \{N_S\}_{S\in \cS})K^{-1} + e^{-R^2/8} \right) + o(1) \,.
		\end{align*}
		Hence taking $L(\Lambda, \eps)\gg 1$, then $R=R(\Lambda, \eps)\gg R_1(\Lambda, L)$, then $K=K(\Lambda, \eps)\gg K_1(\Lambda, L, R)$ and finally $T(\Lambda, \cM, \eps)\gg 1$ finishes the proof of Lemma \ref{Lem_g_tau-nbhd-restored-heat-evol}.

		\section{Proof of Theorem \ref{thm:main}}\label{sec:iteration}
		
		We argue as sketched in Section \ref{subsec:strategy}. 
		
		Let $\tau\mapsto \cM_\tau$ be the RMCF of $(M_t)_{0\leq t<T}$ in Theorem \ref{thm:main} based at singular point $(x_0, T)$. Let $\Lambda:= \lambda[M_0]+g(M_0)$ be its entropy and genus upper bound. Let $\Omega_\tau, S_\tau, g_\tau$ be specified as in the beginning of Section \ref{sec:restoration}, and suppose for the sake of contradiction that the multiplicity of tangent flows as in Lemma \ref{lem:common-multiplicity} is $m>1$.
		
		Fix $\eps \in (0, 10^{-4}\Lambda^{-1})$, and then let $L_\eps=L(\Lambda, \eps),\ K_\eps=K(\Lambda, \eps)>1$, $T_\eps=T(\Lambda, \cM, \eps) \gg 1$ be determined by Lemma \ref{Lem_g_tau-nbhd-restored-heat-evol}. For a Lipschitz function $v$ on $\cM_\tau$, let $\cE_\tau(v):=\cE_{\cM_\tau}(v)$ be as in \eqref{eq:extension-energy-R^(3)}, and \[
		\cC_{\eps}(\tau) := \inf\{\cE_{\tau}(v): v\in \Lip(\cM_\tau),\, |v|\leq 1,\, \|v-g_\tau\|_{L^2_{\mu}}\leq \eps\} \,.
		\]
		Note that by Proposition \ref{prop:cost-diverges}, $m>1$ implies that $\cC_\eps(\tau) \to +\infty$ as $\tau\to +\infty$.
		
		On the other hand, for every $a\geq T_\eps$, we can take $v_a\in C^\infty(\cM_a)$ such that \[
		|v_a|\leq 1, \qquad \|v_a-g_a\|_{L^2_\mu}\leq \eps, \qquad \cE_a(v_a) \leq \cC_\eps(a) + 1 \,.
		\] 
		Let $\tau\mapsto v_\tau$ be the heat evolution of $v_a$ over $\tau\in [a, a+2L_\eps]$. By \ref{Lem_g_tau-nbhd-restored-heat-evol} and maximum principle, we can find $a'\in [a+L_\eps, a+2L_\eps]$ such that \[
		|v_{a'}|\leq 1\,, \qquad  \|\Phi\circ v_{a'} - g_{a'}\|_{L^2_\mu} < \eps\,.
		\]
		Hence by \eqref{eq:lipschitz-extension}, \eqref{eq:extension-integrated} and definition of $\cC_\eps(\tau)$, there holds \[
		\cC_{\eps}(a') \leq \cE_{a'}(\Phi\circ v_{a'}) \leq (\Lip\Phi)^2\cdot \cE_{a'}(v_{a'}) \leq 4e^{-L_\eps/2}\cE_{a}(v_a) \leq \frac12 (\cC_\eps(a) + 1) \,.
		\]
		Inductively, this produces $T_\eps=a_1<a_2<\dots \nearrow +\infty$ such that for every $q\geq 1$, \[
		\cC_\eps(a_{q+1})\leq \frac12 (\cC_\eps(a_q) + 1) \,,
		\]
		which forces $\limsup_{q\to +\infty} \cC_\eps(a_q)<+\infty$, contradicting divergence of $\cC_\eps(\tau)$, and finishes the proof of Theorem \ref{thm:main}. 
		
		\begin{remark}
			A similar argument using extension energy for alternating functions in manifolds can prove the following: Let $(M^3,g)$ be a closed Riemannian manifold with $\Ric_M>0$, and let $t\mapsto \Sigma_t$ be a smooth mean curvature flow of closed embedded surfaces in $(M, g)$. Suppose for some $t_j\to\infty$,
			\begin{align*}
				|\Sigma_{t_j}|\to m|S|  \quad  \text{ as varifolds},
			\end{align*}
			where $m\geq 1$ is an integer, $S\neq \emptyset$ is a smooth closed embedded minimal surface. Then $m = 1$.
			We shall not pursue details of that in the paper.
		\end{remark}

		\bibliographystyle{alpha}
		\bibliography{GMT}

\begin{thebibliography}{CM12b}

\bibitem[And12]{Andrews12_Noncollapsing}
Ben Andrews.
\newblock Noncollapsing in mean-convex mean curvature flow.
\newblock {\em Geom. Topol.}, 16(3):1413--1418, 2012.

\bibitem[BK23]{BamlerKleiner23_Multiplicity1}
Richard~H Bamler and Bruce Kleiner.
\newblock On the multiplicity one conjecture for mean curvature flows of
  surfaces.
\newblock {\em arXiv preprint arXiv:2312.02106}, 2023.

\bibitem[Bra78]{Brakke78}
Kenneth~A. Brakke.
\newblock {\em The Motion of a Surface by Its Mean Curvature. (MN-20)}.
\newblock Princeton University Press, Princeton, 1978.

\bibitem[Bre22]{Brendle22_logSob}
Simon Brendle.
\newblock The logarithmic {S}obolev inequality for a submanifold in {E}uclidean
  space.
\newblock {\em Comm. Pure Appl. Math.}, 75(3):449--454, 2022.

\bibitem[BT24]{BrendleTsiamis24}
SIMON Brendle and RAPHAEL Tsiamis.
\newblock Eigenvalue estimates on shrinkers.
\newblock {\em arXiv preprint arXiv:2402.11803}, 2024.

\bibitem[CM12a]{ColdingMinicozzi12_generic}
Tobias~H. Colding and William~P. Minicozzi, II.
\newblock Generic mean curvature flow {I}: generic singularities.
\newblock {\em Ann. of Math. (2)}, 175(2):755--833, 2012.

\bibitem[CM12b]{ColdingMinicozzi12_compactness}
Tobias~H. Colding and William~P. Minicozzi, II.
\newblock Smooth compactness of self-shrinkers.
\newblock {\em Comment. Math. Helv.}, 87(2):463--475, 2012.

\bibitem[CM25]{CM25_Frankel}
Tobias~Holck Colding and William~P. Minicozzi, II.
\newblock A strong {F}rankel theorem for shrinkers.
\newblock {\em Compos. Math.}, 161(5):947--958, 2025.

\bibitem[CW83]{ChoiWang83_1steigen}
Hyeong~In Choi and Ai~Nung Wang.
\newblock A first eigenvalue estimate for minimal hypersurfaces.
\newblock {\em J. Differential Geom.}, 18(3):559--562, 1983.

\bibitem[DX13]{DingXin13_shrinkerEigenv}
Qi~Ding and Y.~L. Xin.
\newblock Volume growth, eigenvalue and compactness for self-shrinkers.
\newblock {\em Asian J. Math.}, 17(3):443--456, 2013.

\bibitem[Hui90]{Huisken90_Mono}
Gerhard Huisken.
\newblock Asymptotic behavior for singularities of the mean curvature flow.
\newblock {\em J. Differential Geom.}, 31(1):285--299, 1990.

\bibitem[Hui98]{Huisken98_CSF}
Gerhard Huisken.
\newblock A distance comparison principle for evolving curves.
\newblock {\em Asian J. Math.}, 2(1):127--133, 1998.

\bibitem[Ilm95]{Ilmanen95_Sing2D}
Tom Ilmanen.
\newblock Singularities of mean curvature flow of surfaces.
\newblock {\em arXiv preprint arXiv:2601.21133}, 1995.

\bibitem[LW19]{LiWang19_extensionMCF}
Haozhao Li and Bing Wang.
\newblock The extension problem of the mean curvature flow ({I}).
\newblock {\em Invent. Math.}, 218(3):721--777, 2019.

\bibitem[Man11]{Mantegazza2011}
Carlo Mantegazza.
\newblock {\em Lecture notes on mean curvature flow}, volume 290 of {\em
  Progress in Mathematics}.
\newblock Birkh\"auser/Springer Basel AG, Basel, 2011.

\bibitem[MD10]{MaDu10}
Li~Ma and Sheng-Hua Du.
\newblock Extension of {R}eilly formula with applications to eigenvalue
  estimates for drifting {L}aplacians.
\newblock {\em C. R. Math. Acad. Sci. Paris}, 348(21-22):1203--1206, 2010.

\bibitem[Sun23]{sun-generic-multi-1}
Ao~Sun.
\newblock Local entropy and generic multiplicity one singularities of mean
  curvature flow of surfaces.
\newblock {\em J. Differential Geom.}, 124(1):169--198, 2023.

\bibitem[SW20]{SunWang2020compactness}
Ao~Sun and Zhichao Wang.
\newblock Compactness of self-shrinkers in r3 with fixed genus.
\newblock {\em Advances in Mathematics}, 367:107110, 2020.

\bibitem[Whi03]{White03}
Brian White.
\newblock The nature of singularities in mean curvature flow of mean-convex
  sets.
\newblock {\em J. Amer. Math. Soc.}, 16(1):123--138, 2003.

\bibitem[Whi05]{White05_MCFReg}
Brian White.
\newblock A local regularity theorem for mean curvature flow.
\newblock {\em Ann. of Math. (2)}, 161(3):1487--1519, 2005.

\end{thebibliography}

	\end{document}